\documentclass[11pt,a4paper]{article}

\usepackage[top=25mm,left=28mm,right=28mm,bottom=25mm]{geometry}
\usepackage[T1]{fontenc}
\usepackage[utf8]{inputenc}
\usepackage{lmodern}
\usepackage{amsmath,amssymb,amsthm,amsfonts,mathtools}
\usepackage{bm}
\usepackage{booktabs}
\usepackage{enumitem}
\usepackage{graphicx}
\usepackage{mathrsfs}
\usepackage[colorlinks=true,linkcolor=blue,citecolor=blue,urlcolor=blue]{hyperref}

\newtheorem{theorem}{Theorem}[section]
\newtheorem{lemma}[theorem]{Lemma}
\newtheorem{corollary}[theorem]{Corollary}

\theoremstyle{definition}

\DeclareMathOperator{\tr}{tr}

\DeclareMathOperator{\Var}{Var}
\DeclareMathOperator{\E}{\mathbb E}
\DeclareMathOperator{\Prb}{\mathbb P}

\usepackage[backend=biber,style=numeric,doi=true,url=false,isbn=false]{biblatex}
\title{A Laplacian Spectral Approach to the Clique Number}
\author{
Hareshkumar Jadav\textsuperscript{1},
Sudipta Mallik\textsuperscript{2},
Priyanshu Pant\textsuperscript{1},
Ranveer Singh\textsuperscript{1}
\\[1ex]
{\small \textsuperscript{1}Department of Computer Science and Engineering,
IIT Indore, India}
\\
{\small \textsuperscript{2}Department of Mathematics and Physics,
Marshall University, Huntington, WV, USA}
}
\date{}

\begin{document}

\maketitle

\begingroup
\renewcommand{\thefootnote}{}
\footnotetext{Email addresses:
\texttt{hareshjadavcse@gmail.com},
\texttt{mallik@marshall.edu},
\texttt{priyanshupant03@gmail.com},
\texttt{ranveer@iiti.ac.in}.}
\endgroup

\begin{abstract}
The clique number of a graph is the maximum size of a set of pairwise adjacent vertices. Given a positive integer \(k\), deciding whether a graph has clique number at least \(k\) is an NP-complete problem. Wilf's inequality provides a spectral lower bound for the clique number in terms of the largest adjacency eigenvalue. In 2018, Elphick and Wocjan proposed a stronger spectral bound using positive adjacency eigenvalues. We introduce a spectral bound using Laplacian eigenvalues, study it for several classes of graphs, and show that for almost all graphs it is stronger than both the Wilf and Elphick--Wocjan bounds.
\end{abstract}



\section{Introduction}
\label{sec:introduction}

Let \(G=(V,E)\) be a simple graph with \(n=|V|\) vertices and \(m=|E|\) edges. Let \(A=A(G)\) be the adjacency matrix of \(G\), and let \(\lambda_1\geq\lambda_2\geq\cdots\geq\lambda_n\) be its eigenvalues. A \emph{clique} in \(G\) is a subset of vertices in which every two distinct vertices are adjacent. The maximum size of a clique in \(G\) is called the \emph{clique number} and is denoted by \(\omega(G)\). Given a graph \(G\) and a positive integer \(k\), deciding whether \(\omega(G)\geq k\) is NP-complete \cite{karp1972}. Spectral bounds provide efficiently computable lower bounds for \(\omega(G)\). In 1986, Wilf \cite{wilf1986} proved
\begin{equation}\label{eq:wilf}
\frac{n}{n-\lambda_1}\leq\omega(G).
\end{equation}

Define \(s^+(G):=\sum_{\lambda_i>0} \lambda_i^2\). Elphick and Wocjan~\cite{elphickwocjan2018} proposed the following strengthening of Wilf's inequality:
\begin{equation}\label{eq:elphick-wocjan}
\frac{n}{n-\sqrt{s^+(G)}}\leq \omega(G).
\end{equation}
Since \(\sqrt{s^+(G)} \geq\lambda_1\), this expression is at least as large as Wilf's bound. The inequality was established for several classes of graphs and for almost all graphs; see, for example, \cite{elphickwocjan2018,elphicklinzwocjan2024}. More recently, Liu, Tang, and Zhang~\cite{liutangzhang2026} claimed a proof of the inequality for all graphs. We refer to the left-hand side of \eqref{eq:elphick-wocjan} as the Elphick--Wocjan bound.

In this work, we introduce a quantity using Laplacian eigenvalues. Let \(D\) be the diagonal matrix of vertex degrees,
and let \(L=D-A\) be the Laplacian matrix of \(G\), with eigenvalues \(\mu_1\geq\mu_2\geq\cdots\geq\mu_n=0\). Let \(\bar d=2m/n\) be the average degree of \(G\). Define
\[
s_L^+(G):=\sum_{\mu_i<\bar d}(\bar d-\mu_i)^2.
\]
We investigate whether every graph satisfies
\begin{equation}
\label{eq:LC}
\sqrt{s_L^+(G)}
\leq
n\left(1-\frac{1}{\omega(G)}\right).
\end{equation}
Whenever $\sqrt{s_L^+(G)}<n$, this inequality is equivalent to
\[
\frac{n}{n-\sqrt{s_L^+(G)}}\leq\omega(G).
\]
Moreover, \eqref{eq:LC} implies $\sqrt{s_L^+(G)}<n$, so the
denominator in this expression is positive whenever
\eqref{eq:LC} holds.

An inequality that holds for almost all graphs need not hold for every graph. For example, an inequality comparing graph energy with Laplacian energy holds for almost all graphs but has counterexamples; see \cite{dulili2010}. This motivates us to investigate both the typical behavior of \eqref{eq:LC} and the graphs for which it fails.

We show that \(s_L^+(G)=s^+(G)\) for regular graphs and compare the two quantities for several classes of graphs. The inequality \eqref{eq:LC} does not hold for every graph. However, our computations on connected graphs of order at most \(9\) show that it holds for all but a very small proportion of the graphs considered. We show that, for \(G\sim G\left(n,\frac{1}{2}\right)\), the proposed Laplacian bound is asymptotically almost surely a valid lower bound for \(\omega(G)\) and is strictly stronger than both the Wilf and Elphick--Wocjan bounds. Thus, it provides a stronger lower bound for almost all graphs. We also give infinite families of connected and disconnected graphs for which \eqref{eq:LC} does not hold.

The paper is organized as follows. In Section~\ref{sec:preliminaries}, we give some basic results about the adjacency and Laplacian quantities. In Section~\ref{sec:families}, we give computational results and consider several classes of graphs. In Section~\ref{sec:random}, we study random graphs. In Section~\ref{sec:counterexamples}, we give counterexamples to \eqref{eq:LC}. We conclude with some remarks and questions.

\section{Preliminaries}
\label{sec:preliminaries}

\subsection{Notation}

Throughout this paper, all graphs are finite, simple, and undirected.
We use the graph and spectral notation introduced in
Section~\ref{sec:introduction}. For \(v\in V\), let \(\deg(v)\) denote
the degree of \(v\). All eigenvalues are counted with multiplicity.
In a displayed spectrum, \(x^{(q)}\) indicates that
the eigenvalue \(x\) occurs with multiplicity \(q\). When the graph
is clear from the context, we suppress \(G\) from the notation.

We write \(\overline G\) for the complement of \(G\) and \(tH\)
for the disjoint union of \(t\) copies of a graph \(H\), where
\(t\) is a positive integer. All graph unions below are disjoint.

In addition to \(s^+(G)\), we define
\[
s^-(G):=\sum_{\lambda_i<0}\lambda_i^2.
\]
We also write
\[
B_W(G):=\frac{n}{n-\lambda_1},
\qquad
B_A(G):=\frac{n}{n-\sqrt{s^+(G)}}.
\]
Similarly, we define
\[
s_L^-(G):=\sum_{\mu_i>\bar d}(\mu_i-\bar d)^2.
\]
Thus \(s_L^+(G)\) and \(s_L^-(G)\) are the sums of squares of the
positive and negative eigenvalues, respectively, of \(\bar dI-L\),
where \(I\) denotes the identity matrix. In particular,
\[
s_L^+(G)+s_L^-(G)
=
\sum_{i=1}^n(\mu_i-\bar d)^2.
\]
Whenever \(\sqrt{s_L^+(G)}<n\), we define
\[
B_L(G):=\frac{n}{n-\sqrt{s_L^+(G)}}.
\]
Thus, whenever \(B_L(G)\) is defined, \eqref{eq:LC} is equivalent
to \(B_L(G)\leq\omega(G)\).

\subsection{Relations between the adjacency and Laplacian quantities}

We first recall an identity of Gutman and Zhou
\cite[Equations~(6)--(8)]{gutman2006laplacian}:
\[
\sum_{i=1}^n(\mu_i-\bar d)^2
=
2m+
\sum_{v\in V(G)}\bigl(\deg(v)-\bar d\bigr)^2.
\]
By definition, the left-hand side equals
$s_L^+(G)+s_L^-(G)$. Moreover,
\[
s^+(G)+s^-(G)
=
\sum_{i=1}^n\lambda_i^2
=
\tr(A^2)
=
2m.
\]
Thus, in our notation, the identity becomes
\begin{equation}
\label{eq:master-identity}
s_L^+(G)+s_L^-(G)
=
s^+(G)+s^-(G)
+
\sum_{v\in V(G)}\bigl(\deg(v)-\bar d\bigr)^2.
\end{equation}

The identity \eqref{eq:master-identity} yields the following
characterization of regular graphs.

\begin{theorem}
\label{cor:regular-equivalences}
For a graph $G$, the following statements are equivalent:
\begin{enumerate}[label=\textup{(\arabic*)}]
    \item $G$ is regular;
    \item $s_L^+(G)+s_L^-(G)=s^+(G)+s^-(G)$;
    \item $s_L^+(G)=s^+(G)$ and $s_L^-(G)=s^-(G)$.
\end{enumerate}
\end{theorem}

\begin{proof}
Suppose first that $G$ is $d$-regular. Then $\bar d=d$ and
$L=dI-A$. Consequently,
the Laplacian eigenvalues, counted with multiplicity, are
$d-\lambda_1,\ldots,d-\lambda_n$.

Since $d-\lambda_i<d$ precisely when $\lambda_i>0$, we have
\[
s_L^+(G)
=
\sum_{\lambda_i>0}
\bigl(d-(d-\lambda_i)\bigr)^2
=
\sum_{\lambda_i>0}\lambda_i^2
=
s^+(G).
\]
Similarly, $d-\lambda_i>d$ precisely when $\lambda_i<0$, so
\[
s_L^-(G)
=
\sum_{\lambda_i<0}
\bigl((d-\lambda_i)-d\bigr)^2
=
\sum_{\lambda_i<0}\lambda_i^2
=
s^-(G).
\]
Thus \textup{(1)} implies \textup{(3)}, and \textup{(3)}
immediately implies \textup{(2)}.

Finally, suppose that \textup{(2)} holds. By
\eqref{eq:master-identity},
\[
\sum_{v\in V(G)}
\bigl(\deg(v)-\bar d\bigr)^2=0.
\]
Every summand is nonnegative, so $\deg(v)=\bar d$ for every
$v\in V(G)$. Hence $G$ is regular, proving that \textup{(2)}
implies \textup{(1)}.
\end{proof}
We next give an upper bound for \(\sqrt{s_L^+(G)}\) in terms of the graph energy and the degree sequence. Recall that the energy of \(G\) is
\[
\mathcal E(G):=\sum_{i=1}^n|\lambda_i|.
\]
We will use the following consequence of Ky Fan's inequality
\cite[Section~1.3]{tao2012random}. For a Hermitian matrix \(X\), let
\(
\lambda_1(X)\geq\lambda_2(X)\geq\cdots\geq\lambda_n(X)
\)
denote its eigenvalues. For Hermitian matrices \(X\) and \(Y\), Ky
Fan's inequality states that, for every \(1\leq k\leq n\),
\[
\sum_{i=1}^k\lambda_i(X+Y)
\leq
\sum_{i=1}^k\lambda_i(X)
+
\sum_{i=1}^k\lambda_i(Y).
\]
Taking \(k\) to be the number of positive eigenvalues of \(X+Y\), and
noting that the sum of the \(k\) largest eigenvalues of a Hermitian
matrix is at most the sum of all its positive eigenvalues, we obtain
\begin{equation}\label{eq:ky-fan-positive}
\sum_{\lambda_i(X+Y)>0}\lambda_i(X+Y)
\leq
\sum_{\lambda_i(X)>0}\lambda_i(X)
+
\sum_{\lambda_i(Y)>0}\lambda_i(Y).
\end{equation}

\begin{theorem}
\label{thm:energy-type-bound-sL}
For every graph \(G\),
\[
\sqrt{s_L^+(G)}
\leq
\frac{\mathcal E(G)}2
+
\sum_{\deg(v)>\bar d}\bigl(\deg(v)-\bar d\bigr).
\]
\end{theorem}

\begin{proof}
Since
\(
\sum_{i=1}^n(\mu_i-\bar d)=0,
\)
we have
\[
\sum_{\mu_i<\bar d}(\bar d-\mu_i)
=
\sum_{\mu_i>\bar d}(\mu_i-\bar d).
\]
Also, since each \(\bar d-\mu_i\) is nonnegative,
\[
\sqrt{s_L^+(G)}
=
\left(
\sum_{\mu_i<\bar d}(\bar d-\mu_i)^2
\right)^{1/2}
\leq
\sum_{\mu_i<\bar d}(\bar d-\mu_i).
\]
Therefore,
\begin{equation}\label{eq:sL-upper-positive}
\sqrt{s_L^+(G)}
\leq
\sum_{\mu_i>\bar d}(\mu_i-\bar d).
\end{equation}
Now write
\[
L-\bar dI=(D-\bar dI)+(-A).
\]
We apply \eqref{eq:ky-fan-positive} with
\(
X=D-\bar dI \text{ and } 
Y=-A.
\)
The positive eigenvalues of \(L-\bar dI\) are
\(\mu_i-\bar d\) for \(\mu_i>\bar d\). The positive eigenvalues of
\(D-\bar dI\) are \(\deg(v)-\bar d\) for
\(\deg(v)>\bar d\), and the positive eigenvalues of \(-A\) are
\(-\lambda_i\) for \(\lambda_i<0\). Hence
\[
\sum_{\mu_i>\bar d}(\mu_i-\bar d)
\leq
\sum_{\deg(v)>\bar d}(\deg(v)-\bar d)
+
\sum_{\lambda_i<0}(-\lambda_i).
\]
Since \(\tr(A)=0\),
\(
\sum_{\lambda_i>0}\lambda_i
=
-\sum_{\lambda_i<0}\lambda_i.
\)
Therefore
\[
\mathcal E(G)
=
\sum_{\lambda_i>0}\lambda_i
+
\sum_{\lambda_i<0}(-\lambda_i)
=
2\sum_{\lambda_i<0}(-\lambda_i),
\]
and hence
\[
\sum_{\lambda_i<0}(-\lambda_i)
=
\frac{\mathcal E(G)}2.
\]
Thus
\[
\sum_{\mu_i>\bar d}(\mu_i-\bar d)
\leq
\frac{\mathcal E(G)}2
+
\sum_{\deg(v)>\bar d}(\deg(v)-\bar d).
\]
Combining this with \eqref{eq:sL-upper-positive} gives
\[
\sqrt{s_L^+(G)}
\leq
\frac{\mathcal E(G)}2
+
\sum_{\deg(v)>\bar d}(\deg(v)-\bar d). \qedhere
\]
\end{proof}

The inequality is sharp, with equality attained by every balanced complete multipartite graph.

\section{Graph families and computational evidence}
\label{sec:families}

We first consider some graph families and compare \(B_L(G)\), \(B_A(G)\), and \(B_W(G)\). We then give computational results for connected graphs of small order. 

\subsection{Some graph families}

We begin with complete bipartite graphs.

\begin{theorem}
\label{thm:Kab-comparison}
Let \(G=K_{a,b}\), where \(1\leq a\leq b\). Then
\(
B_A(G)=B_W(G)
\)
and
\begin{equation}
\label{eq:Kab-difference}
s_L^+(G)-s^+(G)
=
\frac{a(a-b)^2(ab-a-b)}{(a+b)^2}.
\end{equation}
Consequently, whenever \(B_L(G)\) is defined,
\begin{enumerate}[label=\textup{(\arabic*)}]
    \item \(B_L(G)<B_A(G)\) if \(a=1<b\);
    \item \(B_L(G)=B_A(G)\) if \(a=b\);
    \item \(B_L(G)>B_A(G)\) if \(2\leq a<b\).
\end{enumerate}
\end{theorem}

\begin{proof}
The adjacency eigenvalues of \(K_{a,b}\) are
\(\sqrt{ab}\) with multiplicity \(1\), \(-\sqrt{ab}\) with multiplicity \(1\), and \(0\) with multiplicity \(a+b-2\). Thus
\[
s^+(G)=(\sqrt{ab})^2=ab.
\]
Also, \(\lambda_1=\sqrt{ab}\), and hence
\[
B_A(G)
=
\frac{a+b}{a+b-\sqrt{ab}}
=
B_W(G).
\]

The Laplacian eigenvalues of \(K_{a,b}\) are
\(a+b\) with multiplicity \(1\), \(a\) with multiplicity \(b-1\),
\(b\) with multiplicity \(a-1\), and \(0\) with multiplicity \(1\).
Also,
\[
\bar d=\frac{2ab}{a+b}.
\]
If $a<b$, the Laplacian eigenvalues below $\bar d$ are $0$ and $a$,
the latter with multiplicity $b-1$. If $a=b$, only $0$ lies below
$\bar d$. In both cases,
\[
s_L^+(G)
=
(\bar d-0)^2+(b-1)(\bar d-a)^2 =
\left(\frac{2ab}{a+b}\right)^2
+
(b-1)
\left(
\frac{a(b-a)}{a+b}
\right)^2.
\]
Hence
\[
s_L^+(G)-s^+(G)=
\frac{4a^2b^2+a^2(b-1)(b-a)^2-ab(a+b)^2}{(a+b)^2}=
\frac{a(a-b)^2(ab-a-b)}{(a+b)^2}.
\]
This proves \eqref{eq:Kab-difference}. Suppose that $B_L(G)$ is defined. Then
\[
B_L(G)=\frac{a+b}{a+b-\sqrt{s_L^+(G)}},
\qquad
B_A(G)=\frac{a+b}{a+b-\sqrt{s^+(G)}}.
\]
If \(a=b\), then \eqref{eq:Kab-difference} gives
\(s_L^+(G)=s^+(G)\), and hence \(B_L(G)=B_A(G)\).
If \(a<b\), since \(a(a-b)^2>0\), the sign of
\(s_L^+(G)-s^+(G)\) is the sign of
\[
ab-a-b=(a-1)(b-1)-1.
\]
If \(a=1\), then \(ab-a-b=-1<0\). Hence
\(s_L^+(G)<s^+(G)\), and therefore \(B_L(G)<B_A(G)\).
If \(a\geq2\), then \(b\geq3\), and hence
\[
(a-1)(b-1)-1\geq 1\cdot2-1>0.
\]
Thus \(s_L^+(G)>s^+(G)\), and therefore
\(B_L(G)>B_A(G)\).
\end{proof}

Thus, except for stars and balanced complete bipartite graphs, \(B_L(G)\) is larger than both \(B_A(G)\) and \(B_W(G)\) whenever it is defined. We return to the validity of \eqref{eq:LC} for complete bipartite graphs in Section~\ref{sec:counterexamples}.

We next consider balanced complete multipartite graphs. These are complete multipartite graphs in which all parts have the same size. We show that for these graphs all three spectral bounds are equal to the clique number.

\begin{theorem}
\label{thm:balanced-complete-multipartite}
Let \(G=K_{a,\ldots,a}\) be a complete \(r\)-partite graph in which each part has size \(a\), where \(a,r\geq1\). Then
\[
B_L(G)=B_A(G)=B_W(G)=\omega(G)=r.
\]
\end{theorem}

\begin{proof} If $r=1$, then $G$ is edgeless. Hence
$\lambda_1(G)=s^+(G)=s_L^+(G)=0$, and all three quantities
$B_W(G)$, $B_A(G)$, and $B_L(G)$ equal $\omega(G)=1$.
We may therefore assume that $r\geq2$. 
Let \(n=ar\). Each vertex is adjacent to all vertices outside its own
part, so \(G\) is \(a(r-1)\)-regular. Hence
\[
\bar d=a(r-1).
\]
The adjacency eigenvalues of \(G\) are \(a(r-1)\) with multiplicity
\(1\), \(-a\) with multiplicity \(r-1\), and \(0\) with multiplicity
\(r(a-1)\) \cite[Section~3.6]{brouwer2012spectra}. Thus
\[
\lambda_1(G)=a(r-1)
\qquad\text{and}\qquad
s^+(G)=a^2(r-1)^2.
\]
The Laplacian eigenvalues are \(0\) with multiplicity \(1\), \(ar\)
with multiplicity \(r-1\), and \(a(r-1)\) with multiplicity
\(r(a-1)\). Since \(\bar d=a(r-1)\), the only Laplacian eigenvalue
strictly smaller than \(\bar d\) is \(0\). Hence
\[
s_L^+(G)=a^2(r-1)^2.
\]
Therefore
\(
\lambda_1(G)=\sqrt{s^+(G)}=\sqrt{s_L^+(G)}=a(r-1),
\)
and hence,
\[
B_W(G)=B_A(G)=B_L(G)
=
\frac{ar}{ar-a(r-1)}
=
r.
\]
Finally, a clique contains at most one vertex from each part, and
choosing one vertex from each of the \(r\) parts gives a clique of
size \(r\). Thus \(\omega(G)=r\).
\end{proof}

We next consider graphs obtained from a complete graph by deleting a matching. Let
\[
G=K_n\setminus tK_2=\overline{tK_2\cup rK_1},
\qquad
r=n-2t,
\]
where \(t\geq1\). Thus \(r\) is the number of vertices not covered by the deleted matching.

\begin{theorem}
\label{thm:nearperfect-family}
Let \(G=K_n\setminus tK_2\), where \(t\geq1\), and put \(r=n-2t\). Then
\begin{enumerate}[label=\textup{(\arabic*)}]
    \item \(B_L(G)=B_W(G)\) if \(r=0\);
    \item \(B_L(G)<B_W(G)\) if \(r=1\) or \(r=2\);
    \item \(B_L(G)<B_W(G)\) if \(r=3\) and \(t\geq2\);
    \item \(B_L(G)>B_W(G)\) if \(r=3,\ t=1\), or if \(r\geq4\);
    \item \(B_L(G)\leq\omega(G)\).
\end{enumerate}
\end{theorem}

\begin{proof}
Since \(\overline G=tK_2\cup rK_1\), its Laplacian spectrum consists of \(0\) with multiplicity \(t+r\) and \(2\) with multiplicity \(t\). By the relation between the Laplacian spectra of a graph and its complement \cite[Section~1.3.2]{brouwer2012spectra}, the Laplacian spectrum of \(G\) is
\[
0,\qquad (n-2)^{(t)},\qquad n^{(t+r-1)}.
\]
Since \(t+r-1=n-t-1\), this is equivalently
\[
0,\qquad (n-2)^{(t)},\qquad n^{(n-t-1)}.
\]
Also,
\[
\bar d
=
n-1-\frac{2t}{n}
=
n-2+\frac{r}{n}.
\]
Hence
\begin{equation}
\label{eq:sL-matching}
s_L^+(G)
=
\left(n-2+\frac{r}{n}\right)^2
+
t\left(\frac{r}{n}\right)^2.
\end{equation}
Since \(r<n\) and \(t\leq n/2\),
\[
s_L^+(G)
\leq
(n-1)^2+\frac n2
<
n^2.
\]
Thus \(B_L(G)\) is defined.

If \(r=0\), then \(G\) is \((n-2)\)-regular. Hence
\[
s_L^+(G)=(n-2)^2=\lambda_1(G)^2,
\]
and therefore \(B_L(G)=B_W(G)\).

Suppose now that \(r>0\). Partition the vertices into the \(r\) vertices not covered by the matching and the \(2t\) covered vertices. This is an equitable partition with quotient matrix
\[
\begin{bmatrix}
r-1 & 2t\\
r   & 2t-2
\end{bmatrix}.
\]
Its largest eigenvalue is \(\lambda_1(G)\). Therefore
\begin{equation}
\label{eq:lambda-matching}
\lambda_1(G)
=
\frac{n-3+\sqrt{(n-1)^2+4r}}{2}.
\end{equation}
Write \(\lambda=\lambda_1(G)\). The characteristic equation of the quotient matrix is
\[
\lambda^2-(n-3)\lambda-(n+r-2)=0.
\]
Using \(\bar d=n-2+r/n\), we get
\[
\begin{aligned}
(\lambda-\bar d)
\left(\lambda+1+\frac rn\right)
&=
\lambda^2-(n-3)\lambda
-
\left(n-2+\frac rn\right)
\left(1+\frac rn\right)\\
&=
n+r-2
-
\left(n-2+\frac rn\right)
\left(1+\frac rn\right)\\
&=
\frac{r(n-r)}{n^2}
=
\frac{2tr}{n^2}.
\end{aligned}
\]
By \eqref{eq:sL-matching},
\[
\begin{aligned}
\lambda^2-s_L^+(G)
&=
(\lambda-\bar d)(\lambda+\bar d)
-
\frac{tr^2}{n^2}\\
&=
\frac{tr}{n^2}
\left(
\frac{2(\lambda+\bar d)}
{\lambda+1+r/n}
-r
\right)\\
&=
\frac{tr}{n^2}
\left(
\frac{2(n-3)}
{\lambda+1+r/n}
-(r-2)
\right).
\end{aligned}
\]
Thus the comparison between \(B_L(G)\) and \(B_W(G)\) is determined by the expression in parentheses.

If \(r=1\) or \(r=2\), this expression is positive. Hence \(B_L(G)<B_W(G)\).
Suppose that \(r=3\). If \(t=1\), then \(n=5\). Since \(\lambda\geq\bar d\),
\[
\lambda+1+\frac3n
\geq
\frac{26}{5}
>
4
=
2(n-3).
\]
Hence \(\lambda^2-s_L^+(G)<0\), and so \(B_L(G)>B_W(G)\). If \(t\geq2\), then \(n\geq7\). Since \(\lambda\leq n-1\),
\[
\lambda+1+\frac3n
\leq
n+\frac3n
<
2(n-3).
\]
Thus \(\lambda^2-s_L^+(G)>0\), and hence \(B_L(G)<B_W(G)\).

Finally, suppose that \(r\geq4\). Since \(\lambda\geq\bar d\),
\[
\lambda+1+\frac rn
\geq
n-1+\frac{2r}{n}
>
n-3.
\]
Therefore
\[
\frac{2(n-3)}{\lambda+1+r/n}
<
2
\leq
r-2,
\]
and so \(\lambda^2-s_L^+(G)<0\). Hence \(B_L(G)>B_W(G)\). This proves \textup{(1)}--\textup{(4)}.

It remains to prove \textup{(5)}. A clique contains at most one endpoint of each deleted edge. Taking one endpoint from every deleted edge together with all \(r\) uncovered vertices gives a clique. Hence
\[
\omega(G)=t+r=\frac{n+r}{2}.
\]
Thus \(B_L(G)\leq\omega(G)\) is equivalent to
\[
\sqrt{s_L^+(G)}
\leq
\frac{n(n+r-2)}{n+r}.
\]
Put
\[
T:=\frac{n(n+r-2)}{n+r}.
\]
Since
\[
T-\bar d
=
\frac{r(n-r)}{n(n+r)}
=
\frac{2tr}{n(n+r)}
\geq0,
\]
we have
\[
\begin{aligned}
T^2-s_L^+(G)
&=
(T-\bar d)(T+\bar d)
-
t\left(\frac rn\right)^2\\
&\geq
2\bar d(T-\bar d)
-
\frac{tr^2}{n^2}\\
&=
\frac{tr}{n^2}
\left(
\frac{4n\bar d}{n+r}-r
\right).
\end{aligned}
\]
Now \(r\leq n-2\) and \(\bar d\geq n-2\). Hence
\[
r(n+r)
\leq
(n-2)(2n-2)
\leq
4n(n-2)
\leq
4n\bar d.
\]
Therefore \(T^2-s_L^+(G)\geq0\), and so
\[
\sqrt{s_L^+(G)}\leq T.
\]
Thus \(B_L(G)\leq\omega(G)\).
\end{proof}

\subsection{Computational evidence}

We computed \(B_L(G)\), \(B_A(G)\), \(B_W(G)\), and \(\omega(G)\)
for all connected graphs on at most \(9\) vertices. The results for \(4\leq n\leq9\) are summarized in
Table~\ref{tab:computations}. Here a violation means a graph for
which \eqref{eq:LC} fails.

\begin{table}[ht]
\centering
\caption{Computational results for connected graphs on \(4\leq n\leq9\) vertices.}
\label{tab:computations}
\begin{tabular}{rrrrr}
\toprule
\(n\)
& graphs
& violations
& \(B_L>B_A\)
& \(B_L>B_W\)\\
\midrule
4 & 6
  & 0 (0.00\%)
  & 2 (33.33\%)
  & 2 (33.33\%)\\
5 & 21
  & 0 (0.00\%)
  & 17 (80.95\%)
  & 18 (85.71\%)\\
6 & 112
  & 0 (0.00\%)
  & 104 (92.86\%)
  & 106 (94.64\%)\\
7 & 853
  & 1 (0.12\%)
  & 843 (98.83\%)
  & 848 (99.41\%)\\
8 & 11117
  & 15 (0.13\%)
  & 11090 (99.76\%)
  & 11109 (99.93\%)\\
9 & 261080
  & 81 (0.03\%)
  & 261037 (99.98\%)
  & 261073 (99.997\%)\\
\bottomrule
\end{tabular}
\end{table}

The smallest connected counterexample to \eqref{eq:LC} has seven
vertices: no connected graph on at most six vertices violates
the inequality, and \(K_{3,4}\) is the unique connected
counterexample on seven vertices.
Violations are rare in this sample. Moreover, the inequalities
\[
B_L(G)>B_A(G)
\qquad\text{and}\qquad
B_L(G)>B_W(G)
\]
hold for a large proportion of the connected graphs considered.
The computations therefore suggest that, although \eqref{eq:LC} is not valid for every graph, \(B_L(G)\) may usually be stronger than both \(B_A(G)\) and \(B_W(G)\). This leads naturally to the random graph setting. In the next section, we prove that this is indeed correct asymptotically for \(G\left(n,\frac12\right)\).

\section{Random graphs}
\label{sec:random}

Throughout this section, \(G\sim G\left(n,\tfrac12\right)\). Recall that \(G\left(n,\tfrac12\right)\) is the random graph on the vertex set \([n]=\{1,\ldots,n\}\) in which each of the \(\binom n2\) possible edges is present independently with probability \(1/2\). All asymptotic statements are as \(n\to\infty\). A property is said to hold \emph{asymptotically almost surely}, abbreviated a.a.s., if the probability that it holds tends to \(1\).

For real sequences \(a_n\) and positive sequences \(b_n\), we write \(a_n=O(b_n)\) if there exists a constant \(C>0\) such that \(|a_n|\leq Cb_n\) for all sufficiently large \(n\), and \(a_n=o(b_n)\) if \(a_n/b_n\to0\). In particular, \(o(1)\) denotes a quantity tending to zero.

Elphick and Linz~\cite{elphicklinz2024a} proved that, a.a.s.,
\begin{equation}
\label{eq:EL-random}
s^+(G)=\left(\frac38+o(1)\right)n^2.
\end{equation}

We now find the corresponding asymptotic value of
\(s_L^+(G)\). We first estimate the average degree.
We then subtract the average Laplacian matrix from \(L\). This gives,
after a simple rescaling, a random matrix whose eigenvalues are known
well enough for our purpose. This helps us determine
\(s_L^+(G)\), and use the
result to compare the three spectral bounds.

\subsection{The average degree in \(G\left(n,\tfrac12\right)\)}

We first estimate the average degree \(\bar d\).

\begin{lemma}
\label{lem:random-average-degree}
Let \(G\sim G\left(n,\tfrac12\right)\). Then, a.a.s.,
\[
\bar d
=
\left(\frac12+o(1)\right)n.
\]
\end{lemma}

\begin{proof}

Let \(m\) be the
number of edges of \(G\). Since each of the \(\binom n2\) possible
edges is present with probability \(1/2\), its expected contribution
to \(m\) is \(1/2\). Therefore
\[
\E(m)
=
\frac12\binom n2.
\]
For each possible edge \(e\), let \(X_e=1\) if \(e\) is present
in \(G\), and let \(X_e=0\) otherwise. Then
\(\Pr(X_e=1)=\Pr(X_e=0)=1/2\), and \(m\) is the sum of these
independent indicator variables.
Its variance is therefore
\(
\frac12-\left(\frac12\right)^2
=
\frac14.
\)
The choices of the different edges are independent, so their
variances add. Hence
\[
\Var(m)
=
\frac14\binom n2.
\]
Since
\(
\bar d=\frac{2m}{n},
\)
we obtain
\[
\E(\bar d)
=
\frac2n\E(m)
=
\frac{n-1}{2}.
\]
Also, multiplying a random variable by a constant \(c\) multiplies
its variance by \(c^2\). Thus
\[
\Var(\bar d)
=
\frac4{n^2}\Var(m)
=
\frac{n-1}{2n}.
\]
We now show that \(\bar d\) is very close to \(n/2\). Chebyshev's
inequality states that, for a random variable \(X\) with finite
variance and any \(t>0\),
\[
\Prb\bigl(|X-\E(X)|\geq t\bigr)
\leq
\frac{\Var(X)}{t^2}.
\]
Applying this to \(\bar d\), with \(t=\varepsilon\sqrt n\), gives
\[
\Prb\left(
\left|
\bar d-\frac{n-1}{2}
\right|
\geq
\varepsilon\sqrt n
\right)
\leq
\frac{n-1}{2\varepsilon^2n^2}
\longrightarrow0.
\]
Therefore, a.a.s.,
\begin{equation}
\label{eq:random-average-degree-strong}
\bar d
=
\frac n2+o(\sqrt n).
\end{equation}
Since \(\sqrt n=o(n)\), \eqref{eq:random-average-degree-strong} implies, a.a.s.,
\[
\bar d
=
\left(\frac12+o(1)\right)n. \qedhere
\]
\end{proof}

\subsection{The centered Laplacian}
\label{subsec:random-centered-laplacian}

We now turn to the Laplacian matrix. Let \(L=D-A\), with eigenvalues
\(\mu_1\geq\mu_2\geq\cdots\geq\mu_n=0\). We first compute the
expected value of \(L\), by taking the expectation of each of its
entries.
For \(i\neq j\), the entry \(L_{ij}\) is \(-1\) when
\(\{i,j\}\) is an edge and \(0\) otherwise. Since the edge is present
with probability \(1/2\),
\[
\E(L_{ij})
=
-\frac12.
\]
On the diagonal, \(L_{ii}=d_i\), where \(d_i\) is the degree of
vertex \(i\). Each of the other \(n-1\) vertices is adjacent to \(i\)
with probability \(1/2\). Hence
\[
\E(L_{ii})
=
\E(d_i)
=
\frac{n-1}{2}.
\]
Thus
\begin{equation}
\label{eq:expected-laplacian}
\E(L)
=
\frac12(nI-J).
\end{equation}
We now separate the average part of \(L\) from its random part.
Define
\begin{equation}
\label{eq:random-Markov-matrix}
M
:=
2\bigl(L-\E(L)\bigr)
=
2L-nI+J.
\end{equation}
The factor \(2\) is convenient because it makes the
off-diagonal entries equal to \(1\) or \(-1\).
For \(i\neq j\),
\[
M_{ij}
=
2\left(-a_{ij}+\frac12\right)
=
1-2a_{ij}.
\]
If \(\{i,j\}\) is not an edge, then \(a_{ij}=0\) and
\(M_{ij}=1\). If \(\{i,j\}\) is an edge, then \(a_{ij}=1\) and
\(M_{ij}=-1\). Therefore, for \(i<j\), the entries \(M_{ij}\)
independently take the values \(1\) and \(-1\), each with probability
\(1/2\). In particular,
\[
\E(M_{ij})=0
\qquad\text{and}\qquad
\Var(M_{ij})=1.
\]
On the diagonal,
\[
M_{ii}
=
2d_i-(n-1).
\]
The off-diagonal entries in row \(i\) satisfy
\[
\sum_{j\neq i}M_{ij}
=
\sum_{j\neq i}(1-2a_{ij})
=
(n-1)-2d_i.
\]
Therefore
\[
M_{ii}
=
-\sum_{j\neq i}M_{ij},
\]
so every row of \(M\) sums to \(0\).

A symmetric random matrix whose entries above the diagonal are
independent and identically distributed with mean \(0\) and variance
\(1\), and whose rows all sum to \(0\), is called a
\emph{Markov matrix}. Thus \(M\) is a Markov matrix.

\subsection{The Markov matrix estimate}
\label{subsec:random-markov}
We now recall the spectral result about Markov matrices that we need.
If a real symmetric matrix \(N\) has eigenvalues
\(\lambda_1(N),\ldots,\lambda_n(N)\), its \emph{empirical spectral
distribution} is the function
\[
W_N(x)
=
\frac1n
\bigl|
\{i:\lambda_i(N)\leq x\}
\bigr|.
\]
Thus \(W_N(x)\) is the fraction of the eigenvalues of \(N\) that are
at most \(x\).

Bryc, Dembo and Jiang~\cite[Theorem~1.3]{brycdembojiang2006} proved
that there is a fixed probability distribution \(\Psi\) such that, almost surely,
\[
W_{M/\sqrt n}(x)
\longrightarrow
\Psi(x)
\]
for every real number \(x\) as \(n\to\infty\). In other words, for
large \(n\), the normalized eigenvalues \(\lambda_i(M)/\sqrt n\) are
distributed approximately according to \(\Psi\).

We only need two properties of \(\Psi\). By
\cite[Theorem~3]{dulili2010}, \(\Psi\) is symmetric about \(0\).
Its second moment is
\begin{equation}
\label{eq:Psi-second-moment}
\int_{\mathbb R}x^2\,d\Psi(x)=2.
\end{equation}
Moreover, by \cite[Equation~(6)]{dulili2010}, for every positive
integer \(k\),
\begin{equation}
\label{eq:Psi-moment-convergence}
\frac1n\sum_{i=1}^n
\left(\frac{\lambda_i(M)}{\sqrt n}\right)^k
\longrightarrow
\int_{\mathbb R}x^k\,d\Psi(x)
\end{equation}
almost surely as \(n\to\infty\).

\begin{lemma}
\label{lem:Markov-square-sums}
For the matrix \(M\) defined in
\eqref{eq:random-Markov-matrix}, a.a.s.,
\[
\frac1{n^2}
\sum_{i=1}^n\lambda_i(M)^2
=
2+o(1),
\qquad
\frac1{n^2}
\sum_{\lambda_i(M)<0}\lambda_i(M)^2
=
1+o(1).
\]
\end{lemma}

\begin{proof}
Taking \(k=2\) in \eqref{eq:Psi-moment-convergence} and using
\eqref{eq:Psi-second-moment}, we obtain
\[
\frac1n
\sum_{i=1}^n
\left(
\frac{\lambda_i(M)}{\sqrt n}
\right)^2
\longrightarrow
2.
\]
Therefore
\[
\frac1{n^2}
\sum_{i=1}^n
\lambda_i(M)^2
=
2+o(1).
\]
For the second part, since \(\Psi\) is symmetric about \(0\),
\eqref{eq:Psi-second-moment} gives
\[
\int_{(-\infty,0)}x^2\,d\Psi(x)=1.
\]
The convergence of the distributions and of the second moments then
gives
\[
\frac1n
\sum_{\lambda_i(M)<0}
\left(
\frac{\lambda_i(M)}{\sqrt n}
\right)^2
=
1+o(1).
\]
Therefore
\[
\frac1{n^2}
\sum_{\lambda_i(M)<0}
\lambda_i(M)^2
=
1+o(1). \qedhere
\]
\end{proof}

\subsection{Asymptotics of \(s_L^+(G)\)}
\label{subsec:random-laplacian}

We now use the Markov matrix estimate to determine \(s_L^+(G)\).
Recall that
\[
s_L^+(G)
=
\sum_{\mu_i<\bar d}(\bar d-\mu_i)^2.
\]
We first estimate the contribution of
\(\mu_1,\ldots,\mu_{n-1}\), and then add the contribution of
\(\mu_n=0\).

\begin{lemma}
\label{lem:threshold-shift}
Let \(x_1,\ldots,x_{n-1}\) be real numbers such that
\[
\frac1n\sum_{i=1}^{n-1}x_i^2=O(1),
\]
and let \(c_n=o(1)\). Then
\[
\frac1n
\sum_{x_i<c_n}(c_n-x_i)^2
=
\frac1n
\sum_{x_i<0}x_i^2
+
o(1).
\]
\end{lemma}

\begin{proof}
If \(x_i<0\) and \(x_i<c_n\), then
\[
\begin{aligned}
\left|(c_n-x_i)^2-x_i^2\right|
&=
\left|c_n^2-2c_nx_i\right| \leq
c_n^2+2|c_n||x_i|.
\end{aligned}
\]
If \(x_i\) satisfies exactly one of \(x_i<0\) and \(x_i<c_n\), then
\(x_i\) lies between \(0\) and \(c_n\). Hence
\(
|x_i|\leq |c_n|
\text{ and }
|c_n-x_i|\leq |c_n|,
\)
so the corresponding term is at most \(c_n^2\).
 Therefore
\[
\left|
\frac1n\sum_{x_i<c_n}(c_n-x_i)^2
-
\frac1n\sum_{x_i<0}x_i^2
\right|
\leq
2|c_n|\frac1n\sum_{i=1}^{n-1}|x_i|
+
2c_n^2.
\]
By the Cauchy--Schwarz inequality,
\[
\frac1n\sum_{i=1}^{n-1}|x_i|
\leq
\left(
\frac1n\sum_{i=1}^{n-1}x_i^2
\right)^{1/2}
=
O(1).
\]
Since \(c_n=o(1)\), the right-hand side is \(o(1)\).
\end{proof}

\begin{lemma}
\label{lem:random-nonzero-laplacian}
Let \(G\sim G\left(n,\tfrac12\right)\). Then, a.a.s.,
\[
\sum_{\substack{i\leq n-1\\ \mu_i<\bar d}}
(\bar d-\mu_i)^2
=
\left(\frac14+o(1)\right)n^2.
\]
\end{lemma}

\begin{proof}
Recall that
\[
M=2L-nI+J.
\]
Since \(L\mathbf{1}=0\) and \(J\mathbf{1}=n\mathbf{1}\), we have
\(M\mathbf{1}=0\).

Since \(L\) is symmetric, we may choose an orthonormal basis of
eigenvectors containing \(\mathbf{1}/\sqrt n\), corresponding to
\(\mu_n=0\). Every other eigenvector is orthogonal to
\(\mathbf{1}\). Thus, if \(Lv=\mu_i v\) and
\(v\perp\mathbf{1}\), then \(Jv=0\), and hence
\[
Mv
=
(2L-nI+J)v
=
(2\mu_i-n)v.
\]
Therefore the other \(n-1\) eigenvalues of \(M\) are
\(2\mu_i-n\), for \(i=1,\ldots,n-1\).

For \(i=1,\ldots,n-1\), put
\begin{equation}
\label{eq:normalized-L-eigenvalue}
x_i
=
\frac{2\mu_i-n}{\sqrt n}.
\end{equation}
Since the remaining eigenvalue of \(M\) is \(0\),
Lemma~\ref{lem:Markov-square-sums} gives, a.a.s.,
\begin{equation}
\label{eq:normalized-L-second-moment}
\frac1n\sum_{i=1}^{n-1}x_i^2
=
2+o(1),
\end{equation}
and
\begin{equation}
\label{eq:normalized-L-negative-half}
\frac1n
\sum_{\substack{i\leq n-1\\x_i<0}}
x_i^2
=
1+o(1).
\end{equation}

We now replace the threshold \(n/2\) by \(\bar d\). By
Lemma~\ref{lem:random-average-degree},
\[
\bar d-\frac n2=o(\sqrt n)
\]
a.a.s. Define
\[
c_n
=
\frac{2(\bar d-n/2)}{\sqrt n}.
\]
Then \(c_n=o(1)\) a.a.s., and by
\eqref{eq:normalized-L-eigenvalue},
\[
\frac{2(\bar d-\mu_i)}{\sqrt n}
=
c_n-x_i.
\]
Thus
\(
\mu_i<\bar d \)
if and only if
\(x_i<c_n.
\)
By \eqref{eq:normalized-L-second-moment},
\[
\frac1n\sum_{i=1}^{n-1}x_i^2=O(1),
\]
and by \eqref{eq:normalized-L-negative-half},
\[
\frac1n\sum_{x_i<0}x_i^2=1+o(1).
\]
Lemma~\ref{lem:threshold-shift} therefore gives
\begin{equation}
\label{eq:random-L-bulk}
\frac1n
\sum_{x_i<c_n}(c_n-x_i)^2
=
1+o(1)
\end{equation}
a.a.s.
Finally,
\[
\bar d-\mu_i
=
\frac{\sqrt n}{2}(c_n-x_i).
\]
Hence, by \eqref{eq:random-L-bulk},
\[
\begin{aligned}
\sum_{\substack{i\leq n-1\\\mu_i<\bar d}}
(\bar d-\mu_i)^2
&=
\frac n4\sum_{x_i<c_n}(c_n-x_i)^2\\
&=
\left(\frac14+o(1)\right)n^2.
\end{aligned}
\]
\end{proof}

We can now determine \(s_L^+(G)\).

\begin{theorem}
\label{thm:random-laplacian}
Let \(G\sim G\left(n,\tfrac12\right)\). Then, a.a.s.,
\[
s_L^+(G)
=
\left(\frac12+o(1)\right)n^2.
\]
\end{theorem}

\begin{proof}
The Laplacian always has the eigenvalue \(\mu_n=0\). By
Lemma~\ref{lem:random-average-degree},
\[
\bar d
=
\left(\frac12+o(1)\right)n
\]
a.a.s., and in particular \(\bar d>0\) a.a.s. Thus the zero
eigenvalue is included in the sum defining \(s_L^+(G)\), and its
contribution is
\[
(\bar d-0)^2
=
\bar d^2
=
\left(\frac14+o(1)\right)n^2.
\]
By Lemma~\ref{lem:random-nonzero-laplacian}, the remaining Laplacian
eigenvalues below \(\bar d\) contribute
\[
\left(\frac14+o(1)\right)n^2.
\]
Therefore
\[
\begin{aligned}
s_L^+(G)
&=
\left(\frac14+o(1)\right)n^2
+
\left(\frac14+o(1)\right)n^2
 =
\left(\frac12+o(1)\right)n^2. \qedhere
\end{aligned}
\]
\end{proof}

Thus the two parts contribute equally. The zero Laplacian eigenvalue
contributes \((\frac14+o(1))n^2\), while the remaining Laplacian
eigenvalues below \(\bar d\) contribute another
\((\frac14+o(1))n^2\).

\subsection{Comparison of the spectral bounds}
\label{subsec:random-comparison}

We can now compare the three spectral bounds.

\begin{theorem}
\label{thm:random-comparison}
Let \(G\sim G\left(n,\tfrac12\right)\). Then, a.a.s., \(B_L(G)\) is defined and
\[
B_W(G)<B_A(G)<B_L(G)\leq\omega(G).
\]
\end{theorem}

\begin{proof}
We first determine \(B_W(G)\). Let \(\lambda_1(A)\) be the largest
eigenvalue of the adjacency matrix of \(G\). For
\(G\sim G\left(n,\tfrac12\right)\), Juhász~\cite{juhasz1981} proved that
\[
\lambda_1(A)
=
\left(\frac12+o(1)\right)n
\]
a.a.s. Hence
\begin{equation}
\label{eq:random-BW}
\begin{aligned}
B_W(G)
&=
\frac{n}{n-\lambda_1(A)}
=
\frac{1}{1-\lambda_1(A)/n}=
\frac{1}{1-1/2}+o(1).
\end{aligned}
\end{equation}

For \(B_A(G)\), we use \eqref{eq:EL-random}. Since
\[
s^+(G)
=
\left(\frac38+o(1)\right)n^2
\]
a.a.s., we have
\[
\frac{\sqrt{s^+(G)}}{n}
=
\sqrt{\frac38}+o(1).
\]
Therefore,
\begin{equation}
\label{eq:random-BA}
\begin{aligned}
B_A(G)
&=
\frac{n}{n-\sqrt{s^+(G)}}
=
\frac{1}{1-\sqrt{s^+(G)}/n}=
\frac{1}{1-\sqrt{3/8}}+o(1).
\end{aligned}
\end{equation}

Similarly, Theorem~\ref{thm:random-laplacian} gives
\[
\frac{\sqrt{s_L^+(G)}}{n}
=
\frac1{\sqrt2}+o(1)
\]
a.a.s. In particular, \(\sqrt{s_L^+(G)}<n\) a.a.s., so \(B_L(G)\)
is defined a.a.s. Moreover,
\begin{equation}
\label{eq:random-BL}
\begin{aligned}
B_L(G)
&=
\frac{n}{n-\sqrt{s_L^+(G)}}
=
\frac{1}{1-\sqrt{s_L^+(G)}/n}=
\frac{1}{1-1/\sqrt2}+o(1).
\end{aligned}
\end{equation}

We now compare the limiting values in
\eqref{eq:random-BW}-\eqref{eq:random-BL}. Since
\[
\frac12
<
\sqrt{\frac38}
<
\frac1{\sqrt2},
\]
and the function \(x\mapsto(1-x)^{-1}\) is strictly increasing for
\(0<x<1\), we have
\[
2
=
\frac{1}{1-1/2}
<
\frac{1}{1-\sqrt{3/8}}
<
\frac{1}{1-1/\sqrt2}
=
2+\sqrt2.
\]
The three limiting values are distinct, so the same strict ordering
holds a.a.s.:
\[
B_W(G)<B_A(G)<B_L(G).
\]

It remains to compare \(B_L(G)\) with the clique number. Since
$2+\sqrt2<4$
and \eqref{eq:random-BL} gives \(B_L(G)=2+\sqrt2+o(1)\), we have
\(
B_L(G)<4
\)
a.a.s.

We now show that \(G\) contains a clique of order \(4\) a.a.s.
Choose \(\lfloor n/4\rfloor\) pairwise disjoint sets of four
vertices. For any one of these sets to induce a \(K_4\), all six
possible edges among its four vertices must be present. Since each
edge is present independently with probability \(1/2\), this happens
with probability
\[
\left(\frac12\right)^6
=
\frac1{64}.
\]
Because the chosen sets are vertex-disjoint, these events depend on
disjoint sets of edges and are therefore independent. Hence the
probability that none of them induces a \(K_4\) is
\[
\left(1-\frac1{64}\right)^{\lfloor n/4\rfloor}
=
\left(\frac{63}{64}\right)^{\lfloor n/4\rfloor},
\]
which tends to \(0\). Thus
$\omega(G)\geq4$
a.a.s. Combining the two estimates gives
\[
B_L(G)<4\leq\omega(G)
\]
a.a.s., and therefore
$B_L(G)\leq\omega(G)$
a.a.s. Together with the strict ordering established above, this
proves the theorem.
\end{proof}

\section{Counterexamples and limitations}
\label{sec:counterexamples}

Although \eqref{eq:LC} holds for almost all graphs, it does not hold for every graph. We now investigate the exceptional cases by studying two families of counterexamples.

We first return to complete bipartite graphs. The computations in
Section~\ref{sec:families} showed that \(K_{3,4}\) is a
counterexample. We determine exactly which complete bipartite graphs
violate \eqref{eq:LC}. We then consider balanced complete
multipartite graphs. These satisfy equality in \eqref{eq:LC}, but we
show that adding isolated vertices can make the inequality fail.

\subsection{Complete bipartite graphs}
\label{subsec:Kab-counterexamples}

Theorem~\ref{thm:Kab-comparison} compares the Laplacian and
adjacency expressions for complete bipartite graphs.
We now determine when the Laplacian expression satisfies
the proposed clique-number inequality. Since
$\omega(K_{a,b})=2$, inequality \eqref{eq:LC} becomes
\[
\sqrt{s_L^+(K_{a,b})}\leq\frac{a+b}{2}.
\]
The following theorem gives an exact classification of
the pairs $(a,b)$ for which this inequality fails.
\begin{theorem}
\label{thm:complete-bipartite-failure}
Let \(G=K_{a,b}\), where \(1\leq a\leq b\). If \(a\leq2\), then
\(G\) satisfies \eqref{eq:LC}. If \(a\geq3\), then \(G\) violates
\eqref{eq:LC} if and only if
\[
a
<
b
<
a\left(2a-3+2\sqrt{a^2-3a+1}\right).
\]
\end{theorem}

\begin{proof}
Since \(\omega(G)=2\), the graph \(G\) violates \eqref{eq:LC} if and
only if
\begin{equation}
\label{eq:Kab-failure-condition}
4s_L^+(G)>(a+b)^2.
\end{equation}

From the proof of Theorem~\ref{thm:Kab-comparison}, we have
\[
s_L^+(G)
=
\left(\frac{2ab}{a+b}\right)^2
+
(b-1)
\left(\frac{a(b-a)}{a+b}\right)^2.
\]
We therefore compare \(4s_L^+(G)\) with \((a+b)^2\). Using
\(16a^2b^2-(a+b)^4
=-(a-b)^2(a^2+6ab+b^2)\), we obtain
\begin{equation}
\label{eq:Kab-failure-difference}
4s_L^+(G)-(a+b)^2
=
\frac{(a-b)^2}{(a+b)^2}
\bigl(4a^2b-5a^2-6ab-b^2\bigr).
\end{equation}

If \(a=b\), then the right-hand side is \(0\), so equality holds in
\eqref{eq:LC}. We may therefore assume that \(a<b\). In this case
\((a-b)^2/(a+b)^2>0\). Hence, by
\eqref{eq:Kab-failure-condition} and
\eqref{eq:Kab-failure-difference}, \(G\) is a counterexample exactly
when
\begin{equation}
\label{eq:Kab-quadratic-condition}
-b^2+(4a^2-6a)b-5a^2>0.
\end{equation}

For \(a=1\), the left-hand side of
\eqref{eq:Kab-quadratic-condition} is
\(-b^2-2b-5=-(b+1)^2-4<0\). For \(a=2\), it is
\(-b^2+4b-20=-(b-2)^2-16<0\). Thus no complete bipartite graph with
\(a\leq2\) violates \eqref{eq:LC}.

Suppose now that \(a\geq3\). The two roots of the quadratic in
\eqref{eq:Kab-quadratic-condition} are
\[
b_{\pm}
=
a\left(2a-3\pm2\sqrt{a^2-3a+1}\right).
\]
Since the coefficient of \(b^2\) is negative, the expression is
positive exactly when \(b_-<b<b_+\).

It remains to locate the smaller root. Since \(a\geq3\), we have
\(a^2-3a+1\geq(a-2)^2\), and therefore
\(\sqrt{a^2-3a+1}\geq a-2\). Hence \(b_-\leq a\).
Since we are already assuming \(a<b\), the condition \(b_-<b\) is
automatic. Thus \(G\) violates \eqref{eq:LC} exactly when
\[
a
<
b
<
b_+
=
a\left(2a-3+2\sqrt{a^2-3a+1}\right).
\]
\end{proof}

The theorem gives an infinite family of connected counterexamples.

\begin{corollary}
\label{cor:Kab-infinite-counterexamples}
For every integer \(q\geq3\), the graph \(K_{q,q+1}\) violates
\eqref{eq:LC}.
\end{corollary}

\begin{proof}
For \(q\geq3\), we have
\[
q
<
q+1
<
5q
\leq
q\left(2q-3+2\sqrt{q^2-3q+1}\right).
\]
The result now follows from
Theorem~\ref{thm:complete-bipartite-failure}.
\end{proof}

The first graph in this family is \(K_{3,4}\), which is also the
smallest counterexample found in our computations.

\subsection{Balanced multipartite graphs with isolated vertices}
\label{subsec:multipartite-isolates}

By Theorem~\ref{thm:balanced-complete-multipartite}, a balanced
complete multipartite graph satisfies \(B_L(G)=\omega(G)\). We now
ask what happens when isolated vertices are added. The clique number
does not change, but each isolated vertex adds another zero Laplacian
eigenvalue. As we shall see, these additional zero eigenvalues can
make \eqref{eq:LC} fail.

\begin{theorem}
\label{thm:balanced-multipartite-isolates-strict}
Let
\[
G
=
K_{\underbrace{a,a,\ldots,a}_{k\text{ times}}}
\cup sK_1,
\]
where \(k\geq2\), \(a\geq1\), and \(s\geq1\). Then
\(\omega(G)=k\), and \(G\) violates \eqref{eq:LC} if and only if
\[
\frac{k^2a^2\sqrt{s+1}}{(ka+s)^2}>1.
\]
Moreover, \(B_L(G)\) is defined and satisfies
\(B_L(G)>\omega(G)\) if and only if
\[
1
<
\frac{k^2a^2\sqrt{s+1}}{(ka+s)^2}
<
\frac{k}{k-1}.
\]
\end{theorem}

\begin{proof}
Put \(n=ka+s\). A clique contains at most one vertex from each of the
\(k\) parts of the complete multipartite component, while choosing
one vertex from every part gives a clique of size \(k\). The isolated
vertices do not increase the clique number. Hence \(\omega(G)=k\).

We next compute \(s_L^+(G)\). The Laplacian spectrum of the balanced
complete \(k\)-partite component is
\[
0,\qquad
(ka)^{(k-1)},\qquad
\bigl((k-1)a\bigr)^{(k(a-1))}.
\]
Adding \(s\) isolated vertices adds \(s\) further zero eigenvalues.
Thus the Laplacian spectrum of \(G\) is
\[
0^{(s+1)},\qquad
(ka)^{(k-1)},\qquad
\bigl((k-1)a\bigr)^{(k(a-1))}.
\]

The graph has \(\binom{k}{2}a^2\) edges, and hence
\[
\bar d
=
\frac{k(k-1)a^2}{ka+s}.
\]
Since \(s\geq1\), we have \(0<\bar d<(k-1)a<ka\). Therefore the only
Laplacian eigenvalues below \(\bar d\) are the \(s+1\) zero
eigenvalues. It follows that
\[
s_L^+(G)
=
(s+1)\bar d^2
=
\frac{k^2(k-1)^2a^4(s+1)}{(ka+s)^2}.
\]
Since \(n=ka+s\), we obtain
\begin{equation}
\label{eq:multipartite-isolates-normalized}
\frac{\sqrt{s_L^+(G)}}{n}
=
\frac{k(k-1)a^2\sqrt{s+1}}{(ka+s)^2}.
\end{equation}

We now determine when \eqref{eq:LC} fails. Since
\(\omega(G)=k\), inequality \eqref{eq:LC} is equivalent to
\[
\frac{\sqrt{s_L^+(G)}}{n}
\leq
\frac{k-1}{k}.
\]
Thus \(G\) violates \eqref{eq:LC} if and only if
\[
\frac{\sqrt{s_L^+(G)}}{n}
>
\frac{k-1}{k}.
\]
Using \eqref{eq:multipartite-isolates-normalized}, this is equivalent
to
\[
\frac{k^2a^2\sqrt{s+1}}{(ka+s)^2}>1.
\]

It remains to determine when \(B_L(G)\) is defined and exceeds the
clique number. By definition, \(B_L(G)\) is defined when
\(\sqrt{s_L^+(G)}<n\). Under this condition,
\(B_L(G)>k\) if and only if
\[
\frac{n}{n-\sqrt{s_L^+(G)}}>k,
\]
which is equivalent to
\[
\frac{\sqrt{s_L^+(G)}}{n}
>
\frac{k-1}{k}.
\]
Therefore \(B_L(G)\) is defined and satisfies
\(B_L(G)>\omega(G)=k\) if and only if
\[
\frac{k-1}{k}
<
\frac{\sqrt{s_L^+(G)}}{n}
<
1.
\]
Substituting \eqref{eq:multipartite-isolates-normalized} and
multiplying by \(k/(k-1)\) gives
\[
1
<
\frac{k^2a^2\sqrt{s+1}}{(ka+s)^2}
<
\frac{k}{k-1}.
\]
\end{proof}

Taking \(k=2\) and \(s=1\) gives a simple infinite family of
disconnected counterexamples.

\begin{corollary}
\label{cor:isolated-vertex-counterexamples}
For every \(a\geq3\),
\[
B_L(K_{a,a}\cup K_1)
>
2
=
\omega(K_{a,a}\cup K_1).
\]
\end{corollary}

\begin{proof}
For \(k=2\) and \(s=1\), the quantity in
Theorem~\ref{thm:balanced-multipartite-isolates-strict} is
\[
\frac{4a^2\sqrt2}{(2a+1)^2}.
\]
For every \(a\geq3\),
\[
1
<
\frac{36\sqrt2}{49}
\leq
\frac{4a^2\sqrt2}{(2a+1)^2}
<
\sqrt2
<
2.
\]
The result follows from
Theorem~\ref{thm:balanced-multipartite-isolates-strict}.
\end{proof}

\section{Open problems}
\label{sec:open-problems}

We end with a few questions suggested by our results. For almost all graphs, the Laplacian bound is a valid lower bound for the clique number and is strictly stronger than both the Wilf and Elphick--Wocjan bounds. However, \eqref{eq:LC} does not hold for every graph, as shown by the counterexamples in Section~\ref{sec:counterexamples}. It would be interesting to understand more precisely when the inequality holds and whether the Laplacian approach can be extended further.

\begin{enumerate}
    \item Characterize the connected graphs \(G\) for which
    \eqref{eq:LC} fails, that is,
    \[
    \sqrt{s_L^+(G)}
    >
    n\left(1-\frac{1}{\omega(G)}\right).
    \]

    \item For a fixed \(p\in(0,1)\), is \(B_L(G)\) a.a.s. well
    defined and a valid lower bound for \(\omega(G)\) when
    \(G\sim G(n,p)\)? For which values of \(p\) is it a.a.s.
    stronger than the Wilf and Elphick--Wocjan bounds?

    \item Is there a natural modification of \(s_L^+(G)\),
    possibly using a matrix different from \(L\), that yields
    a valid lower bound for \(\omega(G)\) for every graph?
\end{enumerate}

\printbibliography

\end{document}